\documentclass[a4paper,11pt]{amsart}

\usepackage[a4paper,left=28mm,right=28mm,top=28mm,bottom=28mm]{geometry}
\usepackage{mathtools}
\usepackage{amssymb}
\usepackage{tikz}
\usetikzlibrary{arrows.meta}
\usepackage{aliascnt}
\usepackage[colorlinks=true,linkcolor=blue,citecolor=blue]{hyperref}

\newtheorem{maintheorem}{Theorem}

\newtheorem{theorem}{Theorem}[section]

\newaliascnt{lemma}{theorem}
\newtheorem{lemma}[lemma]{Lemma}
\aliascntresetthe{lemma}

\newaliascnt{proposition}{theorem}
\newtheorem{proposition}[proposition]{Proposition}
\aliascntresetthe{proposition}

\newaliascnt{corollary}{theorem}

\aliascntresetthe{corollary}

\theoremstyle{definition}

\newaliascnt{definition}{theorem}
\newtheorem{definition}[definition]{Definition}
\aliascntresetthe{definition}

\newaliascnt{example}{theorem}
\newtheorem{example}[example]{Example}
\aliascntresetthe{example}

\theoremstyle{remark}

\newaliascnt{remark}{theorem}
\newtheorem{remark}[remark]{Remark}
\aliascntresetthe{remark}

\newcommand{\smw}{\mathrm{MW}^*(\Sigma,\beta)}
\newcommand{\sfan}{(\Sigma,\beta)}
\newcommand{\aop}{A^*_{\mathrm{op}}(\mathcal{X}_{\Sigma,\beta})}
\newcommand{\ts}{\mathcal{X}_{\Sigma,\beta}}

\title{The Integral Operational Chow Ring of Non-strict Toric Stacks}

\author{Sota Suzuki}

\address{Department of Mathematics, Graduate School of Science, The University of Osaka}
\email{u956309e@ecs.osaka-u.ac.jp}


\begin{document}

\begin{abstract}
  For a non-strict stacky fan $(\Sigma,\beta)$ in the sense of Geraschenko and Satriano with $\Sigma$ complete, we define a graded ring $\mathrm{MW}^*(\Sigma,\beta)$ of Minkowski weights.
  We prove that this ring is canonically isomorphic to the integral operational Chow ring of the corresponding non-strict toric stack.
  This extends the result of Fulton and Sturmfels for complete toric varieties.
  We also give a formula for the pullback induced by a morphism of non-strict stacky fans.
  For the canonical stack morphism, which gives a stacky resolution of singularities, we describe the induced pullback in terms of the Stanley--Reisner presentation and give a sufficient condition for its injectivity with integral coefficients.
\end{abstract}

\maketitle

\setcounter{tocdepth}{1}

\section{Introduction}

For a singular variety, the Chow group does not have a natural intersection product in general.
Fulton and MacPherson \cite{fultonmacpherson} defined the operational Chow ring $A^*_\mathrm{op}(X)$ for every scheme $X$, which agrees with the usual Chow ring $A^*(X)$ when $X$ is smooth.
For toric varieties, this ring has explicit combinatorial descriptions.
Let $\Sigma$ be a fan on a lattice $L$, and let $X_\Sigma$ be the associated toric variety with dense torus $T_L$.
When $\Sigma$ is complete, Fulton and Sturmfels \cite{FULTON1997335} showed that $A^*_\mathrm{op}(X_\Sigma)$ is isomorphic to the ring of Minkowski weights on $\Sigma$.
Without assuming completeness, Payne \cite{Payne} proved that the equivariant operational Chow ring $A^*_{\mathrm{op},T_L}(X_\Sigma)$, defined in \cite{edidin-graham}, is isomorphic to the ring of integral piecewise polynomial functions on $\Sigma$.
When $\Sigma$ is complete, Katz and Payne \cite{KatzPayne} described the natural map $A^*_{\mathrm{op},T_L}(X_\Sigma)\to A^*_\mathrm{op}(X_\Sigma)$.

The operational Chow ring of a quotient stack $[X/G]$ is identified with the equivariant operational Chow ring $A^*_{\mathrm{op},G}(X)$ \cite[Section~2.1]{EdidinSatriano2020}.
Consequently, Payne's result can be regarded as a description of the operational Chow ring of the quotient stack $[X_\Sigma/T_L]$.
Geraschenko and Satriano introduced non-strict toric stacks associated with non-strict stacky fans $(\Sigma,\beta\colon L\to N)$, where $\Sigma$ is a fan on a lattice $L$ and $\beta\colon L\to N$ is a homomorphism to a finitely generated abelian group $N$ \cite{GS1}.
Since non-strict toric stacks include both toric varieties and quotient stacks of the form $[X_\Sigma/T_L]$ as special cases, it is natural to extend the results of Fulton--Sturmfels and Payne to this setting.
The purpose of this paper is to give a description of the integral operational Chow ring of the non-strict toric stack associated with a non-strict stacky fan $(\Sigma,\beta)$ with $\Sigma$ complete.

For a non-strict stacky fan $(\Sigma,\beta)$, the associated non-strict toric stack is $\mathcal{X}_{\Sigma,\beta}=[X_\Sigma/G_\beta]$, where $G_\beta$ is a diagonalizable group determined by $\beta$ that acts on $X_\Sigma$ through $T_L$.
Let $R_\beta$ be the symmetric algebra of the character group of $G_\beta$. 
It is canonically isomorphic to $A^*_\mathrm{op}(BG_\beta)$, and the morphism $\ts\to BG_\beta$ makes $A^*_\mathrm{op}(\ts)$ a graded $R_\beta$-algebra.
When $\Sigma$ is complete, we define a Minkowski weight of codimension $k$ on $(\Sigma,\beta)$ to be an assignment $\mathcal{W}$ that associates to each cone $\sigma\in\Sigma$ an element 
\[
\mathcal{W}(\sigma)\in R_\beta^{k-\mathrm{codim}(\sigma)}
\]
and satisfies a balancing condition. 
Here $R_\beta^q$ denotes the degree-$q$ part of $R_\beta$, with $R_\beta^q=0$ for $q<0$.
Minkowski weights of all codimensions form a graded $R_\beta$-algebra $\mathrm{MW}^*(\Sigma,\beta)$, whose multiplication is given by the fan displacement rule. 
Our main result is the following.

\begin{maintheorem}\label{thmmain}
  Let $(\Sigma,\beta\colon L\to N)$ be a non-strict stacky fan.
  Suppose that $\Sigma$ is complete.
  Then there is a canonical isomorphism of graded $R_\beta$-algebras 
  \[
  \aop\cong\smw,\quad \alpha\mapsto \mathcal{W}_\alpha,
  \]
  where $\mathcal{W}_\alpha$ is the Minkowski weight defined in \autoref{defalpha}.
\end{maintheorem}

For $\beta=\mathrm{id}_L$, this recovers the theorem of Fulton and Sturmfels, and for the zero homomorphism $\beta\colon L\to 0$, it is compatible with the result of Payne, as explained in \autoref{remfsp}.
We prove the theorem by applying the results of \cite{CMN} to finite-dimensional approximations of $\ts$ by toric variety bundles.

In \autoref{thmpul}, we give an explicit formula for the pullback induced by a morphism of non-strict stacky fans $(\Sigma,\beta)\to (\Sigma',\beta')$ with $\Sigma$ and $\Sigma'$ complete.
We also consider the canonical stack morphism $\pi\colon\mathcal{X}_{\widetilde{\Sigma},\widetilde{\beta}}\to\ts$, which is a stacky resolution of singularities \cite[Section~5]{GS1}.
In \autoref{propcan}, using the Stanley--Reisner presentation $\mathrm{SR}(\Sigma,\beta)$ of the integral Chow ring of $\mathcal{X}_{\widetilde{\Sigma},\widetilde{\beta}}$ given in \cite[Proposition~3.1]{suzuki2026integralchowringsmooth}, we give a formula for the pullback
\[
\pi^*\colon\mathrm{MW}^*(\Sigma,\beta)\longrightarrow \mathrm{SR}(\Sigma,\beta).
\]
For a toric variety, it is known that the pullback along the canonical stack morphism is injective with rational coefficients by \cite[Theorem~1.1]{EdidinSatriano2020}; see also \cite[p.~1652]{ER}.
In \autoref{propinj}, we give a sufficient condition for $\pi^*$ to be injective with integral coefficients.

The paper is organized as follows.
In Section~2, we review non-strict toric stacks, operational Chow rings of quotient stacks, and toric variety bundles.
In Section~3, we define Minkowski weights on non-strict stacky fans, prove \autoref{thmmain}, and compare our description with the Stanley--Reisner presentation.
In Section~4, we study pullbacks along morphisms of non-strict stacky fans and the canonical stack morphism.

\subsection*{Notation and convention}

Throughout this paper, we work over an algebraically closed field $k$ of characteristic zero, and all group actions are on the left.

For a smooth equidimensional scheme $X$, we write $A^q(X)=A_{\mathrm{dim}(X)-q}(X)$ for the Chow group in codimension $q$, while $A_{\mathrm{op}}^q(X)$ denotes the $q$-th operational Chow group.
If a commutative group scheme $G$ acts on schemes $X$ and $Y$, we write $(X\times Y)/G$ for the quotient by the diagonal action $g\cdot (x,y)=(gx,gy)$, whereas $X\times^GY$ denotes the quotient by the antidiagonal action $g\cdot (x,y)=(gx,g^{-1}y)$.
We denote Cartier duality by $D(-)$.

For a fan $\Sigma$, let $\Sigma(1)$ and $\Sigma_{\mathrm{max}}$ denote the sets of rays and maximal cones of $\Sigma$, respectively.
For each $\sigma\in\Sigma$, let $\sigma(1)$ denote the set of rays of $\sigma$, and let $U_\sigma$, $O_\sigma$, and $V(\sigma)$ denote the corresponding affine open subset, orbit, and orbit closure, respectively.
For each $\rho\in\Sigma(1)$, let $u_\rho$ be its primitive generator.

\subsection*{Acknowledgements}

I would like to thank my supervisor, Takehiko Yasuda, for valuable comments and suggestions on this paper.
I also thank Kazuto Inaguchi for helpful discussions on toric varieties.

\section{Preliminaries}

In this section, we recall the definitions and basic properties of non-strict toric stacks, operational Chow rings of quotient stacks, and toric variety bundles.

\subsection{Non-strict toric stacks}

We recall the construction of non-strict toric stacks from \cite{GS1}.

Let $(\Sigma,\beta\colon L\to N)$ be a non-strict stacky fan. Let $C(\beta)$ be the mapping cone of $\beta$, and let $C(\beta)^*=\mathbf{R}\mathrm{Hom}_{\mathbb Z}(C(\beta),\mathbb Z)$ be its derived dual.
For $i=0,1$, let $G_\beta^i$ be the diagonalizable group scheme determined by $D(G_\beta^i)=H^i(C(\beta)^*)$, and define $G_\beta=G_\beta^0\oplus G_\beta^1$. 
The composite of the natural homomorphism $L^*\to D(G_\beta^1)$ and the inclusion $D(G_\beta^1)\hookrightarrow D(G_\beta)$ is denoted by $\delta_\beta\colon L^*\to D(G_\beta)$.
By Cartier duality, $\delta_\beta$ determines a homomorphism $G_\beta\to T_L$, through which $G_\beta$ acts on $X_\Sigma$.

\begin{definition}
  The \textit{non-strict toric stack} associated with $\sfan$ is $\ts=[X_\Sigma/G_\beta]$.
\end{definition}

We also recall the notion of a morphism of non-strict stacky fans.

\begin{definition}[{\cite[Definition~3.2]{GS1}}]\label{defmor}
  A \textit{morphism of non-strict stacky fans}
  \[
  (\Sigma,\beta\colon L\to N)\longrightarrow (\Sigma',\beta'\colon L'\to N')
  \]
  is a pair of homomorphisms $\Phi\colon L\to L'$ and $\phi\colon N\to N'$ such that $\beta'\circ\Phi=\phi\circ\beta$ and, for every cone $\sigma\in \Sigma$, $\Phi_\mathbb{R}(\sigma)$ is contained in a cone of $\Sigma'$.
\end{definition}

A morphism of non-strict stacky fans $(\Phi,\phi)$ induces a morphism of toric varieties $f_\Phi\colon X_\Sigma\to X_{\Sigma'}$ and a compatible homomorphism $G_\beta\to G_{\beta'}$, and hence a morphism
\[
\ts\longrightarrow \mathcal{X}_{\Sigma',\beta'}.
\]

\subsection{Operational Chow rings of quotient stacks}\label{subsecop}

We recall the definition of (equivariant) operational Chow rings.
For a scheme $X$, an operational class $c\in A^k_\mathrm{op}(X)$ assigns to every morphism $f\colon Y\to X$ a homomorphism 
\[
c_f\colon A_*(Y)\longrightarrow A_{*-k}(Y)
\]
compatible with proper pushforwards, flat pullbacks, and refined Gysin homomorphisms for regular embeddings \cite{fulton2012intersection}.
Composition of operations makes $A^*_\mathrm{op}(X)=\bigoplus\nolimits_{k\ge 0}A^k_\mathrm{op}(X)$ a graded ring.
When $X$ is smooth and equidimensional, cap product with $[X]$ gives an isomorphism of graded rings $A^*_\mathrm{op}(X)\cong A^*(X)$.

Edidin and Graham defined the equivariant operational Chow ring $A^*_{\mathrm{op},G}(X)$ and the integral operational Chow ring $A^*_\mathrm{op}(\mathcal{X})$  of an algebraic stack $\mathcal{X}$ \cite[Sections~2.6 and 5.3]{edidin-graham}.
For a quotient stack $\mathcal{X}=[X/G]$, we use the identification $A^*_\mathrm{op}(\mathcal{X})=A^*_{\mathrm{op},G}(X)$ stated in \cite[Section~2.1]{EdidinSatriano2020}.
Explicitly, $c\in A^k_{\mathrm{op},G}(X)$ corresponds to the operational Chow class on $[X/G]$ that assigns to every morphism $j\colon S\to [X/G]$ from a scheme the homomorphism
\[
A_i(S)\cong A^G_{i+\mathrm{dim}(G)}(P)\stackrel{c_h}{\longrightarrow} A^G_{i+\mathrm{dim}(G)-k}(P)\cong A_{i-k}(S),
\]
where $P\to S$ and $h\colon P\to X$ are the $G$-torsor and the $G$-equivariant morphism corresponding to $j$.
Both isomorphisms follow from \cite[Proposition~8]{edidin-graham}. See also \cite{edidindan}.

The relation with ordinary operational Chow groups is described using good pairs.
A \textit{good pair} for $G$ is a pair $(V,U)$, where $V$ is a representation of $G$ and $U\subset V$ is a $G$-invariant open subset on which $G$ acts freely, such that a principal bundle quotient $U/G$ exists in the category of schemes.
By \cite[Lemma~9]{edidin-graham}, for every integer $k\ge 0$, there exists a good pair for $G$ such that $\mathrm{codim}(V\setminus U)>k$.

Let $(V,U)$ be a good pair for $G$.
For $c\in A^k_{\mathrm{op},G}(X)=A^k_{\mathrm{op}}([X/G])$, let $c_U\in A^k_\mathrm{op}((X\times U)/G)$ be the pullback of $c$ along the natural morphism $(X\times U)/G\to [X/G]$.
By the identification above, the class $c_U$ is described as follows.
For a morphism $S\to (X\times U)/G$ and $z\in A_i(S)$, let $S_U\to S$ be the pullback of the $G$-torsor $X\times U\to (X\times U)/G$, let $h\colon S_U\to X$ be the induced $G$-equivariant morphism, and let $z_U\in A^G_{i+\mathrm{dim}(G)}(S_U)$ be the class corresponding to $z$ under the isomorphism $A_*(S)\cong A^G_{*+\mathrm{dim}(G)}(S_U)$ of \cite[Proposition~8]{edidin-graham}.
Then $c_U\cap z$ is the class corresponding to $c_h(z_U)$.
See \cite[pp.~620--621]{edidin-graham} and \cite[Section~2.1]{Gon}.

\begin{proposition}[{\cite[Corollary~2]{edidin-graham}}]\label{egcor2}
  Let $k\ge0$ be an integer, let $G$ be a linear algebraic group acting on a separated scheme $X$, and suppose that $X$ admits a $G$-equivariant resolution of singularities.
  Let $(V,U)$ be a good pair for $G$ such that $\mathrm{codim}(V\setminus U)>k$. Then the homomorphism
  \[
  A^k_{\mathrm{op},G}(X)\longrightarrow A^k_\mathrm{op}((X\times U)/G),\quad c\mapsto c_U
  \]
  is an isomorphism.
\end{proposition}

\subsection{Toric variety bundles}\label{subsecbun}

We recall the construction of toric variety bundles from \cite{Carocci2026} and the description of their operational Chow rings from \cite{CMN}.
Let $B$ be a smooth variety and $\Sigma$ a fan on a lattice $L$.
\textit{Bundle data} over $B$ is a pair $(\Sigma,P)$, where $P\to B$ is a $T_L$-torsor called a \textit{mixing collection}, and the associated \textit{toric variety bundle} is 
\[
Y\coloneqq P\times^{T_L}X_\Sigma\stackrel{p}{\longrightarrow} B.
\]
The mixing collection $P$ determines a homomorphism
\[
\delta_P\colon L^*\longrightarrow A^1(B),\quad m\longmapsto c_1(P\times^{T_L}\mathbb{A}^1_m)\cap[B],
\]
where $\mathbb{A}^1_m$ denotes the one-dimensional $T_L$-representation corresponding to $m\in L^*$.

To state the definition of Minkowski weights, we fix the following notation, as in \cite{CMN}.
For each cone $\sigma\in \Sigma$, set $\mathrm{codim}(\sigma)=\mathrm{rank}(L)-\mathrm{dim}(\sigma)$, and write 
\[
L_\sigma=L\cap \mathrm{span}(\sigma),\quad L^*(\sigma)=L^*\cap \sigma^\perp.
\]
If $\tau$ is a facet of $\sigma$, let $n_{\sigma,\tau}\in \sigma\cap L$ be any lattice point whose image generates the one-dimensional lattice $L_\sigma/L_\tau$.
We write $Y(\sigma)=P\times^{T_L}V(\sigma)$ and denote the restriction of $p\colon Y\to B$ by $p_\sigma\colon Y(\sigma)\to B$.

Assume that $\Sigma$ is complete.
Since $B$ is smooth, we write the intersection product multiplicatively.
With this convention, we restate \cite[Definition~3.1]{CMN} in the following equivalent form.

\begin{definition}
  A \textit{Minkowski weight of codimension} $k$ on $Y$ is an assignment that associates an element
  \[
  W(\sigma)\in A^{k-\mathrm{codim}(\sigma)}(B)
  \]
  to each cone $\sigma\in \Sigma$, satisfying
  \[
  \sum_{\substack{\sigma\in\Sigma\\\tau\ \text{is\ a\ facet\ of}\ \sigma}}\langle m,n_{\sigma,\tau}\rangle W(\sigma)=\delta_P(m)W(\tau)
  \]
  for every $\tau\in \Sigma$ and every $m\in L^*(\tau)$.
  We denote the $\mathbb{Z}$-module of these weights by $\mathrm{MW}^k(\Sigma,P,B)$ and set 
  $\mathrm{MW}^*(\Sigma,P,B)=\bigoplus_{k\ge 0}\mathrm{MW}^k(\Sigma,P,B)$.
  This is a graded $A^*(B)$-module.
\end{definition}

We say that a vector $v\in L$ is \textit{generic} for $\Sigma$ if, for every pair $\sigma_1,\sigma_2\in\Sigma$ such that $\sigma_1\cap(\sigma_2+v)$ consists of one point, we have $\mathrm{dim}(\sigma_1)+\mathrm{dim}(\sigma_2)=\mathrm{rank}(L)$.
This definition agrees with that in \cite[Section~4.3]{CMN}, so such vectors always exist.

\begin{definition}\label{defmw}
  Fix a generic vector $v\in L$. For Minkowski weights
  \[
  W_i\in \mathrm{MW}^{k_i}(\Sigma,P,B),\quad i=1,2,
  \]
  we define an assignment $W_1W_2$ by
  \[
  (W_1W_2)(\tau)=\sum_{(\sigma_1,\sigma_2)}[L\colon L_{\sigma_1}+L_{\sigma_2}]W_1(\sigma_1)W_2(\sigma_2),
  \]
  where the sum is taken over ordered pairs $(\sigma_1,\sigma_2)$ of cones containing $\tau$ satisfying the following conditions.
  \begin{enumerate}
    \item $\sigma_1\cap(\sigma_2+v)\neq\emptyset$,
    \item $\mathrm{codim}(\sigma_1)+\mathrm{codim}(\sigma_2)=\mathrm{codim}(\tau)$.
  \end{enumerate}
\end{definition}

\begin{theorem}[{\cite[Theorems~A and B]{CMN}}]\label{thmcmn}
  The product is independent of the choice of the generic vector and makes $\mathrm{MW}^*(\Sigma,P,B)$ a graded $A^*(B)$-algebra.
  The assignment
  \[
  A^*_\mathrm{op}(Y)\longrightarrow \mathrm{MW}^*(\Sigma,P,B),\quad \gamma\longmapsto W_\gamma,
  \]
  where
  \[
  W_\gamma(\sigma)=(p_\sigma)_*(\gamma\cap [Y(\sigma)]),
  \]
  is an isomorphism of graded $A^*(B)$-algebras.
\end{theorem}

\section{Operational Chow Rings of Non-strict Toric Stacks}

In this section, we define Minkowski weights on non-strict stacky fans, prove \autoref{thmmain}, and compare the resulting description with the Stanley--Reisner presentation when the fan is smooth.
Throughout this section, let $(\Sigma,\beta\colon L\to N)$ be a non-strict stacky fan such that $\Sigma$ is complete.

\subsection{Minkowski weights on non-strict stacky fans}\label{secmw}

Following the construction in \autoref{subsecbun}, we define Minkowski weights on non-strict stacky fans.
Set $R_\beta=\mathrm{Sym}D(G_\beta)$, and denote by $R_\beta^q$ its degree-$q$ part, with $R_\beta^q=0$ for $q<0$.
Via the canonical identification $D(G_\beta)=R_\beta^1$, we regard $\delta_\beta$ as a homomorphism $L^*\to R_\beta^1$.

\begin{definition}
  A \textit{Minkowski weight of codimension} $k$ on $(\Sigma,\beta)$ is an assignment that associates an element
  \[
  \mathcal{W}(\sigma)\in R_\beta^{k-\mathrm{codim}(\sigma)}
  \]
  to each cone $\sigma\in \Sigma$, satisfying 
  \[
  \sum_{\substack{\sigma\in\Sigma\\\tau\ \text{is\ a\ facet\ of}\ \sigma}}\langle m,n_{\sigma,\tau}\rangle \mathcal{W}(\sigma)=\delta_\beta(m) \mathcal{W}(\tau)
  \]
  for every $\tau\in \Sigma$ and every $m\in L^*(\tau)$. The $\mathbb{Z}$-module of these weights is denoted by $\mathrm{MW}^k(\Sigma,\beta)$.
  Multiplication in $R_\beta$ makes 
  \[
  \smw=\bigoplus_{k\ge 0}\mathrm{MW}^k(\Sigma,\beta)
  \]
  a graded $R_\beta$-module.
\end{definition}

We next introduce the product.

\begin{definition}\label{defprod}
  Fix a generic vector $v\in L$. For $\mathcal{W}_i\in\mathrm{MW}^{k_i}(\Sigma,\beta)$, define an assignment $\mathcal{W}_1\mathcal{W}_2$ by
  \[
  (\mathcal{W}_1\mathcal{W}_2)(\tau)=\sum_{(\sigma_1,\sigma_2)}[L\colon L_{\sigma_1}+L_{\sigma_2}]\mathcal{W}_1(\sigma_1)\mathcal{W}_2(\sigma_2),
  \]
  where the sum is taken over ordered pairs $(\sigma_1,\sigma_2)$ of cones containing $\tau$ satisfying the conditions in \autoref{defmw}.
\end{definition}

In the proof of \autoref{thmmain}, we show that $\mathcal{W}_1\mathcal{W}_2$ is a Minkowski weight independent of $v$, and that this product makes $\smw$ a graded $R_\beta$-algebra.

\begin{remark}
  To compute Minkowski weights, we use the following matrix description.
  Let $\mathcal{W}$ be a Minkowski weight of codimension $k$ on $(\Sigma,\beta)$.
  We regard $\mathcal{W}$ as a vector 
  \[
  (\mathcal{W}(\sigma))_{\sigma\in\Sigma}\in\bigoplus_{\sigma\in\Sigma}R_\beta^{k-\mathrm{codim}(\sigma)}.
  \]
  For each $\tau\in\Sigma$, fix a basis $\{m_{\tau,i}\}_{i=1}^{\mathrm{codim}(\tau)}$ of $L^*(\tau)$.
  Let $B_{\Sigma,\beta}$ be the matrix with rows indexed by $(\tau,i)$ and columns indexed by $\sigma\in\Sigma$, whose entries are given by 
  \begin{align*}
    B_{(\tau,i),\sigma}=\begin{cases} 
      \langle m_{\tau,i}, n_{\sigma,\tau}\rangle,&\text{if}\ \tau\ \text{is\ a\ facet\ of}\ \sigma \\
      -\delta_\beta(m_{\tau,i}),&\text{if}\ \sigma=\tau,\\
      0,&\text{otherwise}.
     \end{cases}
  \end{align*}
  Then the balancing condition yields
  \[
  \mathrm{MW}^k(\Sigma,\beta)=\mathrm{ker}\left(\bigoplus_{\sigma\in\Sigma}R_\beta^{k-\mathrm{codim}(\sigma)}\xrightarrow{B_{\Sigma,\beta}}\bigoplus_{\tau\in\Sigma}\left(R_\beta^{k-\mathrm{codim}(\tau)+1}\right)^{\oplus \mathrm{codim}(\tau)}\right).
  \]
\end{remark}

\begin{example}\label{exam1}
  Let $n$ and $m$ be positive integers.
  Consider the non-strict stacky fan $(\Sigma,\beta)$, where $\Sigma$ is the complete fan on $L=\mathbb{Z}^2$ with primitive ray generators $u_{\rho_1}=(1,0)$, $u_{\rho_2}=(-1,-n)$, $u_{\rho_3}=(0,1)$, and $\beta$ is given by
  \[
  \mathbb{Z}^2\xrightarrow{\beta=\begin{psmallmatrix} 1 & 0 \\ 0 & m \end{psmallmatrix}} \mathbb{Z}^2.
  \]
  The associated toric variety is $X_\Sigma=\mathbb{P}(1,1,n)$, and we have $D(G_\beta)\cong \mathbb{Z}/m\mathbb{Z}$.
  Therefore, the corresponding toric stack is 
  \[
  \mathcal{X}_{\Sigma,\beta}=[\mathbb{P}(1,1,n)/\mu_m],
  \]
  where $\mu_m$ acts by $\zeta\cdot[z_1\colon z_2\colon z_3]=[z_1\colon z_2\colon \zeta z_3]$. 
  We have $R_\beta\cong \mathbb{Z}[t]/(mt)$ and $\delta_\beta(a,b)=bt$.

  Set $\sigma_{ij}=\mathrm{Cone}(u_{\rho_i},u_{\rho_j})$ and choose $\{(0,1)\}$, $\{(n,-1)\}$, $\{(1,0)\}$, $\{(1,0),(0,1)\}$ as bases of $L^*(\rho_1)$, $L^*(\rho_2)$, $L^*(\rho_3)$, $L^*(0)$, respectively.
  We obtain 
  \[
  B_{\Sigma,\beta}=
  \begin{pmatrix}
    -1 & 0 & 1 & -t & 0 & 0 & 0 \\
    1 & -1 & 0 & 0 & t & 0 & 0\\
    0 & -1 & 1 & 0 & 0 & 0 & 0\\
    0 & 0 & 0 & 1 & -1 & 0 & 0\\
    0 & 0 & 0 & 0 & -n& 1 & -t
  \end{pmatrix},
  \]
  where the columns are indexed by $\sigma_{12}$, $\sigma_{23}$, $\sigma_{31}$, $\rho_1$, $\rho_2$, $\rho_3$, $0$.
  Computing the kernel of $B_{\Sigma,\beta}$, we obtain 
  \[
  \mathrm{MW}^k(\Sigma,\beta)=\left\{\begin{pmatrix}a-tb\\a\\a\\b\\b\\nb+tc\\c\end{pmatrix}\ \middle|\ a\in R_\beta^k,\ b\in R^{k-1}_\beta,\ c\in R^{k-2}_\beta\right\}.
  \]
  Here, for $\mathcal{W}\in \mathrm{MW}^k(\Sigma,\beta)$, we have $a=\mathcal{W}(\sigma_{23})=\mathcal{W}(\sigma_{31})$, $b=\mathcal{W}(\rho_1)=\mathcal{W}(\rho_2)$, and $c=\mathcal{W}(0)$.
  Thus $\mathrm{MW}^*(\Sigma,\beta)$ is a free $R_\beta$-module with homogeneous basis $1,H,P$ of degrees $0,1,2$, respectively, given by 
  \begin{align*}
    1&=(1,1,1,0,0,0,0)^T,\\
    H&=(-t,0,0,1,1,n,0)^T,\\
    P&=(0,0,0,0,0,t,1)^T.
  \end{align*}
  For the generic vector $v=(2,1)$, the fan displacement rule yields 
  \begin{align*}
    (\mathcal{W}_1\mathcal{W}_2)(\sigma_{31})&=\mathcal{W}_1(\sigma_{31})\mathcal{W}_2(\sigma_{31}),\\
    (\mathcal{W}_1\mathcal{W}_2)(\rho_2)&=\mathcal{W}_1(\sigma_{12})\mathcal{W}_2(\rho_2)+\mathcal{W}_1(\rho_2)\mathcal{W}_2(\sigma_{23}),\\
    (\mathcal{W}_1\mathcal{W}_2)(0)&=\mathcal{W}_1(\sigma_{31})\mathcal{W}_2(0)+\mathcal{W}_1(0)\mathcal{W}_2(\sigma_{23})+n\mathcal{W}_1(\rho_1)\mathcal{W}_2(\rho_2).
  \end{align*}
  It follows that $H^2=-tH+nP$ and $HP=P^2=0$, hence we obtain
  \[
  \mathrm{MW}^*(\Sigma,\beta)\cong\frac{\mathbb{Z}[t,H,P]}{(mt,H^2+tH-nP,HP,P^2)}
  \]
  as graded $R_\beta$-algebras.
  By \autoref{thmmain}, this gives a presentation of the operational Chow ring of $\mathcal{X}_{\Sigma,\beta}$.
\end{example}

\subsection{Finite approximations and toric variety bundles}

To apply the results of \autoref{subsecbun}, we describe the finite-dimensional approximations of $\ts$ as toric variety bundles.

Let $(V,U)$ be a good pair for $G_\beta$. Since $U$ is smooth and $U\to U/G_\beta$ is a $G_\beta$-torsor, the scheme $U/G_\beta$ is smooth.
Define $P_U=(T_L\times U)/G_\beta\to U/G_\beta$, where $G_\beta$ acts diagonally.
The $T_L$-action on $P_U$ is given by $s\cdot [t,u]=[st,u]$, which makes $P_U\to U/G_\beta$ a $T_L$-torsor. Let 
\[
Y_U\coloneqq P_U\times^{T_L}X_\Sigma\stackrel{p_U}{\longrightarrow} U/G_\beta
\]
be the associated toric variety bundle.

\begin{lemma}\label{lembun}
  Let $X$ be a $T_L$-scheme, regarded as a $G_\beta$-scheme through $G_\beta\to T_L$.
  There is an isomorphism over $U/G_\beta$
  \[
  P_U\times^{T_L}X\stackrel{\sim}{\longrightarrow} (X\times U)/G_\beta,\quad [[t,u],x]\longmapsto [tx,u].
  \]
\end{lemma}
\begin{proof}
  The map is well-defined, and an inverse is given by $[x,u]\mapsto[[1,u],x]$.
\end{proof}

In particular, we have an isomorphism
\[
Y_U\cong (X_\Sigma\times U)/G_\beta.
\]

\begin{proposition}\label{propapp}
  Let $k\ge 0$. If $\mathrm{codim}(V\setminus U)>k$, then there are natural isomorphisms
  \[
  A^k_\mathrm{op}(\ts)\cong A^k_\mathrm{op}((X_\Sigma\times U)/G_\beta)\cong A^k_\mathrm{op}(Y_U).
  \]
\end{proposition}
\begin{proof}
  A smooth subdivision of $\Sigma$ defines a $T_L$-equivariant resolution of $X_\Sigma$.
  It is also $G_\beta$-equivariant because the $G_\beta$-action is induced by $G_\beta\to T_L$.
  Since $X_\Sigma$ is separated and $\mathrm{codim}(V\setminus U)>k$, \autoref{egcor2} gives the first isomorphism, and \autoref{lembun} gives the second isomorphism.
\end{proof}

For $\chi\in D(G_\beta)$, we denote by $\mathbb{A}^1_\chi$ the one-dimensional representation of $G_\beta$ defined by $g\cdot z=\chi(g)z$.
Since $G_\beta$ is diagonalizable, the homomorphism $D(G_\beta)\to A^1_{\mathrm{op}}(BG_\beta)$, $\chi\mapsto c_1^{G_\beta}(\mathbb{A}_\chi^1)$, induces an isomorphism of graded rings 
\begin{align}\label{eqdiag}
R_\beta\stackrel{\sim}{\longrightarrow} A^*_{\mathrm{op}}(BG_\beta)\cong A^*(BG_\beta).
\end{align}
This isomorphism and pullback along the natural morphism $U/G_\beta\to BG_\beta$ define a homomorphism of graded rings 
\[
\epsilon_U\colon R_\beta\longrightarrow A^*(U/G_\beta).
\]
Its degree-$q$ part $\epsilon^q_U$ is an isomorphism if $\mathrm{codim}(V\setminus U)>q$.
Moreover, for $\chi\in D(G_\beta)$, we have $\epsilon^1_U(\chi)=c_1((\mathbb{A}^1_\chi\times U)/G_\beta)\cap[U/G_\beta]$.

\begin{lemma}\label{lemdelta}
  We have $\delta_{P_U}=\epsilon_U^1\circ \delta_\beta$.
\end{lemma}
\begin{proof}
  For $m\in L^*$, \autoref{lembun} yields an isomorphism $P_U\times^{T_L}\mathbb{A}^1_m\cong (\mathbb{A}^1_{\delta_\beta(m)}\times U)/G_\beta$.
  Hence $\delta_{P_U}(m)=c_1(P_U\times^{T_L}\mathbb{A}^1_m)\cap [U/G_\beta]=\epsilon^1_U(\delta_\beta(m))$.
\end{proof}

\subsection{Proof of the main theorem}

We first show that Minkowski weights on $(\Sigma,\beta)$ correspond to Minkowski weights on the approximations $Y_U$.

\begin{proposition}\label{propmw}
  Let $k\ge 0$, and let $(V,U)$ be a good pair for $G_\beta$ such that $\mathrm{codim}(V\setminus U)>k$.
  For an assignment $\mathcal{W}$ that associates to each cone $\sigma\in \Sigma$ an element $\mathcal{W}(\sigma)\in R_\beta^{k-\mathrm{codim}(\sigma)}$, define an assignment $\Theta^k_U(\mathcal{W})$ by 
  \[
  \Theta^k_U(\mathcal{W})(\sigma)=\epsilon_U^{k-\mathrm{codim}(\sigma)}(\mathcal{W}(\sigma))\in A^{k-\mathrm{codim}(\sigma)}(U/G_\beta),\quad \sigma\in\Sigma.
  \]
  Then $\mathcal{W}\in\mathrm{MW}^k(\Sigma,\beta)$ if and only if $\Theta^k_U(\mathcal{W})\in \mathrm{MW}^k(\Sigma,P_U,U/G_\beta)$.
  Moreover, $\Theta^k_U$ restricts to an isomorphism of $\mathbb{Z}$-modules 
  \[
  \Theta^k_U\colon \mathrm{MW}^k(\Sigma,\beta)\stackrel{\sim}{\longrightarrow}\mathrm{MW}^k(\Sigma,P_U,U/G_\beta).
  \]
\end{proposition}
\begin{proof}
  Suppose first that $\mathcal{W}\in\mathrm{MW}^k(\Sigma,\beta)$.
  For $\tau\in\Sigma$ and $m\in L^*(\tau)$, the balancing condition and \autoref{lemdelta} give
  \begin{align*}
    \sum\langle m,n_{\sigma,\tau}\rangle \Theta^k_U(\mathcal{W})(\sigma)&=\epsilon_U^{k-\mathrm{codim}(\tau)+1}\left(\sum\langle m,n_{\sigma,\tau}\rangle \mathcal{W}(\sigma)\right)\\
                                                              &=\epsilon_U^{k-\mathrm{codim}(\tau)+1}(\delta_\beta(m)\mathcal{W}(\tau))\\
                                                              &=\delta_{P_U}(m)\Theta^k_U(\mathcal{W})(\tau).
  \end{align*}
  Thus $\Theta^k_U(\mathcal{W})$ is a Minkowski weight of codimension $k$ on $Y_U$.
  Since $\epsilon^q_U$ is an isomorphism for $0\le q\le k$, the same argument gives the converse.
  The last assertion follows from the bijectivity of $\Theta^k_U$.
\end{proof}

For each $\sigma\in \Sigma$, let $i_\sigma\colon V(\sigma)\to X_\Sigma$ and $q_\sigma\colon V(\sigma)\to \mathrm{Spec}(k)$ be the closed immersion and the structure morphism, respectively.
Since $\Sigma$ is complete, $q_\sigma$ is proper.

\begin{definition}\label{defalpha}
  For $\alpha\in A^k_\mathrm{op}(\ts)=A^k_{\mathrm{op},G_\beta}(X_\Sigma)$, we define an assignment $\mathcal{W}_\alpha$ by
  \[
  \mathcal{W}_\alpha(\sigma)=(q_\sigma)_*^{G_\beta}(\alpha\cap [V(\sigma)]_{G_\beta})\in A^{k-\mathrm{codim}(\sigma)}(BG_\beta)=R^{k-\mathrm{codim}(\sigma)}_\beta,
  \]
  where $\alpha\cap [V(\sigma)]_{G_\beta}=\alpha_{i_\sigma}([V(\sigma)]_{G_\beta})$.
\end{definition}

\begin{proof}[Proof of \autoref{thmmain}]
  Let $k\ge 0$, and choose a good pair $(V,U)$ for $G_\beta$ such that $\mathrm{codim}(V\setminus U)>k$.
  For $\alpha\in A^k_\mathrm{op}(\ts)$, let $\alpha_U\in A^k_\mathrm{op}(Y_U)$ be the class corresponding to $\alpha$ under the isomorphism in \autoref{propapp}.
  We show that $\mathcal{W}_\alpha\in\mathrm{MW}^k(\Sigma,\beta)$ for every $\alpha$ and that the following diagram commutes:
   \[
  \begin{tikzpicture}[>=stealth]
    \node (A) at (0,0) {$A^k_\mathrm{op}(\mathcal{X}_{\Sigma,\beta})$};
    \node (B) at (4,0) {$\mathrm{MW}^k(\Sigma,\beta)$};
    \node (C) at (0,-1.2) {$A^k_\mathrm{op}(Y_U)$};
    \node (D) at (4,-1.2) {$\mathrm{MW}^k(\Sigma,P_U,U/G_\beta)$};
    \draw[->] (A) -- node[above] {$\scriptstyle \alpha\mapsto \mathcal{W}_\alpha$} (B);
    \draw[->] (A) -- node[below, rotate=90] {$\scriptstyle \sim$} node[left] {$\scriptstyle \alpha\mapsto \alpha_U$} (C);
    \draw[->] (B) -- node[right] {$\scriptstyle \Theta^k_U$} node[above, rotate=90] {$\scriptstyle \sim$}  (D);
    \draw[->] (C) -- node[below] {$\scriptstyle \gamma\mapsto W_\gamma$} node[above] {$\scriptstyle \sim$} (D);
  \end{tikzpicture}
  \]
  Here, the vertical maps and the bottom map are isomorphisms by \autoref{propapp}, \autoref{propmw}, and \autoref{thmcmn}.
  It suffices to show that $\Theta^k_U(\mathcal{W}_\alpha)=W_{\alpha_U}$ for every $\alpha$.
  
  For each $\sigma\in\Sigma$, set $Y_U(\sigma)=P_U\times^{T_L}V(\sigma)$, and denote by $p_{U,\sigma}\colon Y_U(\sigma)\to U/G_\beta$ the restriction of $p_U$.
  By \autoref{lembun}, we have $Y_U(\sigma)\cong (V(\sigma)\times U)/G_\beta$.
  Set $j=k-\mathrm{codim}(\sigma)$ and consider the diagram 
  \[
  \begin{tikzpicture}[>=stealth]
    \node (A) at (0,0) {$A^{G_\beta}_{k-j}(V(\sigma))$};
    \node (B) at (5,0) {$A^{G_\beta}_{-j}(V(\sigma))$};
    \node (C) at (0,-1.2) {$A_{\mathrm{dim}(U/G_\beta)+k-j}(Y_U(\sigma))$};
    \node (D) at (5,-1.2) {$A_{\mathrm{dim}(U/G_\beta)-j}(Y_U(\sigma))$};
    \node (E) at (10,0) {$A^{G_\beta}_{-j}(\mathrm{Spec}(k))$};
    \node (F) at (10,-1.2) {$A_{\mathrm{dim}(U/G_\beta)-j}(U/G_\beta)$\rlap{.}};
    \draw[->] (A) -- node[above] {$\scriptstyle\alpha\cap -$} (B);
    \draw[->] (A) -- node[above, rotate=90] {$\scriptstyle\sim$} (C);
    \draw[->] (B) -- node[above, rotate=90] {$\scriptstyle\sim$} (D);
    \draw[->] (C) -- node[above] {$\scriptstyle \alpha_U\cap -$} (D);
    \draw[->] (B) -- node[above] {$\scriptstyle (q_\sigma)_*^{G_\beta}$} (E);
    \draw[->] (D) -- node[above] {$\scriptstyle (p_{U,\sigma})_*$} (F);
    \draw[->] (E) -- node[right] {$\scriptstyle \epsilon_U^{j}$} (F);
   \end{tikzpicture}
  \]
  The left square commutes by the description of $c_U$ in \autoref{subsecop}, and the right square commutes by the definition of equivariant proper pushforward as in the proof of \cite[Proposition~3]{edidin-graham}.
  Since the first vertical map sends $[V(\sigma)]_{G_\beta}$ to $[Y_U(\sigma)]$, the commutativity of the diagram yields 
  \begin{align*}
    \Theta^k_U(\mathcal{W}_\alpha)(\sigma)&=(p_{U,\sigma})_*(\alpha_U\cap [Y_U(\sigma)])\\
                                          &=W_{\alpha_U}(\sigma).
  \end{align*}
  Therefore, the assignment $\alpha\mapsto \mathcal{W}_\alpha$ defines an isomorphism of $\mathbb{Z}$-modules.

  We next consider the product.
  Let $\alpha_i\in A_\mathrm{op}^{k_i}(\ts)$ for $i=1,2$, and choose a good pair $(V,U)$ for $G_\beta$ such that $\mathrm{codim}(V\setminus U)>k_1+k_2$.
  Since $\epsilon_U$ is a homomorphism of graded rings, we have 
  \begin{align*}
    \Theta^{k_1+k_2}_U(\mathcal{W}_{\alpha_1}\mathcal{W}_{\alpha_2})&=W_{\alpha_{1,U}}W_{\alpha_{2,U}}\\
                                                                    &=W_{(\alpha_1\alpha_2)_U}\\
                                                                    &=\Theta_U^{k_1+k_2}(\mathcal{W}_{\alpha_1\alpha_2}).
  \end{align*}
  By the injectivity of $\Theta_U^{k_1+k_2}$, we obtain $\mathcal{W}_{\alpha_1}\mathcal{W}_{\alpha_2}=\mathcal{W}_{\alpha_1\alpha_2}$.
  This shows that the fan displacement rule defines a graded ring structure on $\mathrm{MW}^*(\Sigma,\beta)$ independent of the choice of the generic vector $v$.
  For $r\in R_\beta$, we have $\mathcal{W}_{r\alpha}(\sigma)=(q_\sigma)_*^{G_\beta}((r\alpha)\cap[V(\sigma)]_{G_\beta})=r\cap(q_\sigma)_*^{G_\beta}(\alpha\cap[V(\sigma)]_{G_\beta})=r\mathcal{W}_\alpha(\sigma)$.
  This completes the proof.
\end{proof}

\begin{remark}\label{remfsp}
  If $\beta=\mathrm{id}_L$, then $G_{\mathrm{id}_L}$ is trivial, $\mathcal{X}_{\Sigma,\mathrm{id}_L}=X_\Sigma$, $R_{\mathrm{id}_L}=\mathbb{Z}$ is concentrated in degree zero and $\delta_{\mathrm{id}_L}=0$.
  Thus a Minkowski weight of codimension $k$ on $(\Sigma,\mathrm{id}_L)$ is supported on cones of codimension $k$, and the balancing condition and the fan displacement rule reduce to those of Fulton and Sturmfels.
  For $\alpha\in A^k_{\mathrm{op}}(X_\Sigma)$ and $\mathrm{codim}(\sigma)=k$, we have
  \[
  \mathcal{W}_\alpha(\sigma)=\mathrm{deg}(\alpha\cap [V(\sigma)]).
  \]
  Hence \autoref{thmmain} agrees with \cite[Theorem~3.1~and~Theorem~4.2]{FULTON1997335}.

  For the zero homomorphism $0\colon L\to 0$, we have $G_0=T_L$, $\mathcal{X}_{\Sigma,0}=[X_\Sigma/T_L]$, $R_0=\mathrm{Sym}_\mathbb{Z}L^*$, and $\delta_0=\mathrm{id}_{L^*}$.
  For each maximal cone $\sigma$, the orbit $O_\sigma=V(\sigma)$ is a $T_L$-fixed point, so $q_\sigma$ is an isomorphism.
  Therefore,
  \[
  \mathcal{W}_\alpha(\sigma)=i^*_\sigma \alpha
  \]
  for $\alpha\in A^k_{\mathrm{op},T_L}(X_\Sigma)$ under the identification $R_0\cong A^*_{\mathrm{op},T_L}(\mathrm{Spec}(k))$.
  By \autoref{thmmain} and \cite[Theorems~1~and~2]{Payne}, the assignment $\mathcal{W}\mapsto (\mathcal{W}(\sigma))_{\sigma\in\Sigma_{\mathrm{max}}}$ identifies $\mathrm{MW}^*(\Sigma,0)$ with the ring $PP^*(\Sigma)$ of integral piecewise polynomial functions on $\Sigma$.
\end{remark}

\subsection{Comparison with the Stanley--Reisner presentation}

In this subsection, we compare \autoref{thmmain} with the Stanley--Reisner presentation of the integral Chow ring obtained in \cite{suzuki2026integralchowringsmooth} for a smooth fan.

For each ray $\rho\in \Sigma(1)$, let $D_\rho$ be the corresponding torus-invariant prime divisor.
For any non-strict stacky fan $(\Sigma,\beta)$, set 
\[
\mathrm{SR}(\Sigma,\beta)\coloneqq\frac{R_\beta[x_\rho\mid\rho\in\Sigma(1)]}{\mathcal{I}_\Sigma+J_{\Sigma,\beta}},
\]
where $\mathcal{I}_\Sigma$ is generated by the monomials $\prod_{\rho\in C}x_\rho$ for all primitive collections $C$ of $\Sigma$, and 
\[
J_{\Sigma,\beta}=\left(\sum_{\rho\in\Sigma(1)}\langle m,u_\rho\rangle x_\rho-\delta_\beta(m)\,\middle|\,m\in L^*\right).
\]

\begin{theorem}[{\cite[Theorem~A]{suzuki2026integralchowringsmooth}}]
  Let $(\Sigma,\beta)$ be a non-strict stacky fan with $\Sigma$ smooth. Then there is an isomorphism of graded $R_\beta$-algebras
  \[
  \mathrm{SR}(\Sigma,\beta)\stackrel{\sim}{\longrightarrow} A^*(\mathcal{X}_{\Sigma,\beta}),\quad x_\rho\longmapsto [D_\rho]_{G_\beta}.
  \]
\end{theorem}

Now suppose that $\Sigma$ is smooth and complete. 
Since cap product with $[X_\Sigma]_{G_\beta}$ identifies $A^*_{\mathrm{op}}(\mathcal{X}_{\Sigma,\beta})$ with $A^*(\mathcal{X}_{\Sigma,\beta})$, the above theorem and \autoref{thmmain} yield an isomorphism of graded $R_\beta$-algebras 
\[
\mathrm{SR}(\Sigma,\beta)\stackrel{\sim}{\longrightarrow} \mathrm{MW}^*(\Sigma,\beta),\quad x_\rho\longmapsto \mathcal{W}_\rho,
\]
where $\mathcal{W}_\rho\coloneqq \mathcal{W}_{c_1^{G_\beta}(\mathcal{O}(D_\rho))}\in \mathrm{MW}^1(\Sigma,\beta)$.
For each $\rho\in\Sigma(1)$, let $\{m_{\rho,\tau}\}_{\tau\in\Sigma_{\mathrm{max}}}$ be the Cartier data of $D_\rho$ \cite[Theorem~4.2.8]{cox2024toric}.
Since $\Sigma$ is smooth and complete, $m_{\rho,\tau}\in L^*$ is uniquely determined by 
\[
\langle m_{\rho,\tau},u_\eta\rangle=-\delta_{\rho,\eta},\quad \eta\in \tau(1).
\]
The next proposition describes $\mathcal{W}_\rho$ explicitly.

\begin{proposition}
  Let $(\Sigma,\beta)$ be a non-strict stacky fan with $\Sigma$ smooth and complete.
  For every $\rho\in \Sigma(1)$ and every $\sigma\in\Sigma$, we have 
  \begin{align*}
  \mathcal{W}_\rho(\sigma)=\begin{cases} -\delta_\beta(m_{\rho,\sigma}), & \mathrm{codim}(\sigma)=0, \\ D_\rho\cdot V(\sigma), & \mathrm{codim}(\sigma)=1, \\ 0,&\mathrm{codim}(\sigma)\ge 2.  \end{cases}
  \end{align*}
\end{proposition}
\begin{proof}
  By the definition of $\mathcal{W}_\rho$, we have 
  \begin{align*}
    \mathcal{W}_\rho(\sigma)&=(q_\sigma)_*^{G_\beta}(c_1^{G_\beta}(i_\sigma^*(\mathcal{O}(D_\rho)))\cap[V(\sigma)]_{G_\beta}).
  \end{align*}
  If $\mathrm{codim}(\sigma)\ge 2$, then $R_\beta^{1-\mathrm{codim}(\sigma)}=0$.
  If $\mathrm{codim}(\sigma)=1$, then the restriction map from equivariant to ordinary Chow groups in \cite[Section~2.2]{edidin-graham} induces the identity on $\mathbb{Z}=A_0^{G_\beta}(\mathrm{Spec}(k))=A_0(\mathrm{Spec}(k))$, and hence 
  \[
  \mathcal{W}_\rho(\sigma)=(q_\sigma)_*(c_1(i_\sigma^*\mathcal{O}(D_\rho))\cap [V(\sigma)])=D_\rho\cdot V(\sigma).
  \]
  Suppose that $\mathrm{codim}(\sigma)=0$.
  Since $D_\rho\mid_{U_\sigma}=\mathrm{div}(\chi^{-m_{\rho,\sigma}})$, we have an isomorphism of $G_\beta$-equivariant line bundles $\mathcal{O}(D_\rho)\mid_{U_\sigma}\cong U_\sigma\times \mathbb{A}^1_{-\delta_\beta(m_{\rho,\sigma})}$.
  Therefore, we obtain $i_\sigma^*\mathcal{O}(D_\rho)\cong V(\sigma)\times\mathbb{A}^1_{-\delta_\beta(m_{\rho,\sigma})}=q^*_\sigma\mathbb{A}^1_{-\delta_\beta(m_{\rho,\sigma})}$, and 
  \begin{align*}
    \mathcal{W}_\rho(\sigma)&=(q_\sigma)_*^{G_\beta}\left(c_1^{G_\beta}(q_\sigma^*\mathbb{A}^1_{-\delta_\beta(m_{\rho,\sigma})})\cap[V(\sigma)]_{G_\beta}\right)\\
                            &=c_1^{G_\beta}(\mathbb{A}^1_{-\delta_\beta(m_{\rho,\sigma})})\cap[\mathrm{Spec}(k)]_{G_\beta}\\
                            &=-\delta_\beta(m_{\rho,\sigma}),
  \end{align*}
  where the last equality follows from \eqref{eqdiag}.
\end{proof}

\section{Functoriality}

In this section, we describe the pullback on operational Chow rings induced by a morphism of non-strict stacky fans in terms of Minkowski weights.

\subsection{Pullbacks in operational Chow theory}

We first consider morphisms of quotient stacks and the induced pullbacks on operational Chow rings.
Let $g\colon G\to H$ be a homomorphism of commutative linear algebraic groups and let $f\colon X\to Y$ be a $g$-equivariant morphism from a $G$-scheme $X$ to an $H$-scheme $Y$.
Regarding $Y$ as a $G$-scheme through $g$, let 
\[
f_G\colon [X/G]\longrightarrow [Y/G],\quad g_Y\colon [Y/G]\longrightarrow [Y/H]
\]
be the morphisms induced by $f$ and $g$, respectively, and set $F=g_Y\circ f_G$.
Explicitly, $g_Y$ sends a $G$-torsor $P\to S$ with a $G$-equivariant morphism $h\colon P\to Y$ to the $H$-torsor $H\times^GP\to S$ with the $H$-equivariant morphism $\widetilde{h}\colon H\times^GP\to Y$, $[a,p]\mapsto a\cdot h(p)$.
The pullback $F^*\colon A^*_{\mathrm{op}}([Y/H])\to A^*_\mathrm{op}([X/G])$ is given by $(F^*c)_j=c_{F\circ j}$ for every morphism $j\colon S\to [X/G]$ from a scheme.

The following lemma is used to compare Minkowski weights under a change of groups.

\begin{lemma}\label{lempul}
  Let $Z$ be an $H$-scheme of pure dimension $d$, regarded as a $G$-scheme through $g$.
  Suppose that its structure morphism $q\colon Z\to \mathrm{Spec}(k)$ is proper.
  Then, for every $\alpha\in A^k_{\mathrm{op},H}(Z)$, we have 
  \[
  q_*^G(g^*_Z\alpha\cap [Z]_G)=g^*_{\mathrm{Spec}(k)}(q_*^H(\alpha\cap [Z]_H))
  \]
  in $A^{k-d}(BG)$.
\end{lemma}
\begin{proof}
  Choose a good pair $(V,U)$ for $G$ such that $\mathrm{codim}(V\setminus U)>k$, and set $B=U/G$.
  Let $Q=H\times^GU\to B$ be the induced $H$-torsor.
  The $H$-equivariant isomorphism 
  \[
  H\times^G(Z\times U)\stackrel{\sim}{\longrightarrow} Z\times Q,\quad [a,z,u]\longmapsto (a\cdot z,[a,u])
  \]
  induces an isomorphism $(Z\times U)/G\cong (Z\times Q)/H$.
  By the definition of equivariant Chow groups and \cite[Proposition~8]{edidin-graham}, we have identifications $A_i^G(Z)\cong A_{i+\mathrm{dim}(B)}((Z\times U)/G)\cong A^H_{i+\mathrm{dim}(Q)}(Z\times Q)$ for $i=d,d-k$, and $A^G_{d-k}(\mathrm{Spec}(k))\cong A_{d-k+\mathrm{dim}(B)}(B)\cong A^H_{d-k+\mathrm{dim}(Q)}(Q)$.
  Let $\mathrm{pr}_1$, $\mathrm{pr}_2$ be the projections from $Z\times Q$, and let $r\colon Q\to \mathrm{Spec}(k)$ be the structure morphism.
  These identifications send $[Z]_G$ to $[Z\times Q]_H$ and identify $q_*^G$ with $(\mathrm{pr}_2)^H_*$.
  
  The composites $(Z\times U)/G\to [Z/G]\xrightarrow{g_Z}[Z/H]$ and $B\to BG\xrightarrow{g_{\mathrm{Spec}(k)}}BH$ correspond to the $H$-torsors $Z\times Q$ and $Q$ with the $H$-equivariant morphisms $\mathrm{pr}_1$ and $r$, respectively.
  Therefore, the two sides of the asserted equality correspond respectively to $(\mathrm{pr}_2)^H_*(\alpha_{\mathrm{pr}_1}([Z\times Q]_H))$ and $r^*_Hq_*^H(\alpha\cap [Z]_H)$.
  Consider the Cartesian square 
  \[
  \begin{tikzpicture}[>=stealth]
    \node (A) at (0,0) {$Z\times Q$};
    \node (B) at (2,0) {$Z$};
    \node (C) at (0,-1.2) {$Q$};
    \node (D) at (2,-1.2) {$\mathrm{Spec}(k)$};
    \draw[->] (A) -- node[above] {$\scriptstyle \mathrm{pr}_1$} (B);
    \draw[->] (A) -- node[left] {$\scriptstyle \mathrm{pr}_2$} (C);
    \draw[->] (B) -- node[right] {$\scriptstyle q$}   (D);
    \draw[->] (C) -- node[below] {$\scriptstyle r$} (D);
  \end{tikzpicture}
  \]
  Since $q$ is proper and $r$ is flat, we have 
  \begin{align*}
    (\mathrm{pr}_2)^H_*(\alpha_{\mathrm{pr}_1}([Z\times Q]_H))&=(\mathrm{pr}_2)^H_*(\mathrm{pr}_1)^*_H(\alpha\cap [Z]_H)\\
                                                            &=r^*_Hq_*^H(\alpha\cap[Z]_H).
  \end{align*}
\end{proof}

\subsection{Pullback formula for Minkowski weights}\label{subsecpmw}
In this subsection, we give a pullback formula for Minkowski weights.
We first consider the pushforward along the graph of the induced toric morphism and then prove the formula.
Let 
\[(\Phi,\phi)\colon (\Sigma,\beta\colon L\to N)\longrightarrow (\Sigma',\beta'\colon L'\to N')\]   
be a morphism of non-strict stacky fans, and let $g\colon G_\beta\to G_{\beta'}$ be the induced group homomorphism.
Regarding $X_{\Sigma'}$ as a $G_\beta$-scheme through $g$, let $f_\beta\colon [X_\Sigma/G_\beta]\to [X_{\Sigma'}/G_\beta]$ and $g_{\Sigma'}\colon [X_{\Sigma'}/G_\beta]\to [X_{\Sigma'}/G_{\beta'}]$
be the morphisms induced by $f_\Phi$ and $g$, respectively, and set $F=g_{\Sigma'}\circ f_\beta\colon \mathcal{X}_{\Sigma,\beta}\longrightarrow \mathcal{X}_{\Sigma',\beta'}$.
The Cartier dual $D(g)\colon D(G_{\beta'})\to D(G_\beta)$ of $g$ induces a homomorphism of graded rings $g^*\colon R_{\beta'}\to R_\beta$.
Under the identifications in \eqref{eqdiag}, this corresponds to the pullback $g^*_{\mathrm{Spec}(k)}\colon A^*(BG_{\beta'})\to A^*(BG_\beta)$.

We say that a vector $v\in L'$ is \textit{generic} for $\Phi$ if, for every pair $\sigma\in \Sigma$, $\sigma'\in\Sigma'$ such that $\sigma\cap\Phi^{-1}_\mathbb{R}(\sigma'+v)$ consists of one point, we have $\mathrm{dim}(\sigma)+\mathrm{dim}(\sigma')=\mathrm{rank}(L')$.
Since this definition agrees with that in \cite[Section~4.2]{CMN}, such vectors always exist.
We will use the following elementary consequence of genericity.

\begin{lemma}\label{lemge}
  Let $v$ be generic for $\Phi$.
  If $\sigma\in\Sigma$ and $\sigma'\in\Sigma'$ satisfy $\Phi_\mathbb{R}(\sigma)\cap(\sigma'+v)\neq\emptyset$, then 
  \[
  \Phi_\mathbb{R}(\mathrm{span}(\sigma))+\mathrm{span}(\sigma')=L'_\mathbb{R}.
  \]
\end{lemma}
\begin{proof}
  Define $q\colon L_\mathbb{R}\oplus L_\mathbb{R}'\to L'_\mathbb{R}$ by $q(x,x')=\Phi_\mathbb{R}(x)-x'$.
  Since the nonempty polyhedron $(\sigma\times\sigma')\cap q^{-1}(v)$ contains no line, it has a vertex $(y,y')$.
  Let $\tau$ and $\tau'$ be the faces of $\sigma$ and $\sigma'$ whose relative interiors contain $y$ and $y'$, respectively.
  Then the restriction of $q$ to $\mathrm{span}(\tau)\oplus\mathrm{span}(\tau')$ is injective.
  Indeed, if $(h,h')$ lies in its kernel, then for sufficiently small $\epsilon>0$, 
  \[
  (y,y')\pm \epsilon (h,h')\in (\tau\times\tau')\cap q^{-1}(v).
  \]
  Since $(y,y')$ is a vertex, we have $(h,h')=0$.
  In particular, $(\tau\times \tau')\cap q^{-1}(v)=\{(y,y')\}$, or equivalently, $\tau\cap\Phi^{-1}_\mathbb{R}(\tau'+v)=\{y\}$.
  Since $v$ is generic for $\Phi$, we have $\mathrm{dim}(\tau)+\mathrm{dim}(\tau')=\mathrm{rank}(L')$.
  Thus the restriction of $q$ is an isomorphism, so $\Phi_\mathbb{R}(\mathrm{span}(\tau))+\mathrm{span}(\tau')=L'_\mathbb{R}$.
  The assertion follows from $\tau\subseteq \sigma$ and $\tau'\subseteq \sigma'$.
\end{proof}

Let $\Gamma\colon X_\Sigma\to X_\Sigma\times X_{\Sigma'}$ be the graph of $f_\Phi$, where $X_{\Sigma}\times X_{\Sigma'}$ is endowed with the diagonal $G_\beta$-action.

\begin{lemma}\label{lemgra}
  Fix a generic vector $v$ for $\Phi$.
  For every $\sigma\in \Sigma$, we have 
  \[
  (\Gamma\circ i_\sigma)^{G_\beta}_*[V(\sigma)]_{G_\beta}=\sum_{(\sigma_1,\sigma')}[L'\colon \Phi(L_{\sigma_1})+L'_{\sigma'}](i_{\sigma_1}\times i_{\sigma'})^{G_\beta}_*[V(\sigma_1)\times V(\sigma')]_{G_\beta},
  \]
  where the sum is over all pairs $(\sigma_1,\sigma')\in \Sigma\times \Sigma'$ satisfying 
  \[
  \sigma\subseteq\sigma_1,\ \Phi_\mathbb{R}(\sigma)\subseteq \sigma',\ \mathrm{codim}(\sigma_1)+\mathrm{codim}(\sigma')=\mathrm{codim}(\sigma),\ \Phi_\mathbb{R}(\sigma_1)\cap(\sigma'+v)\neq\emptyset.
  \]
\end{lemma}
\begin{proof}
  This is the equivariant analogue of \cite[Theorem~4.5]{FULTON1997335}.
  The same proof works, since the rational functions used there are $G_\beta$-invariant.
  Note that the proof does not require the fans to be complete.
\end{proof}

Now suppose that $\Sigma$ and $\Sigma'$ are complete. By \autoref{thmmain}, the pullback along $F$ induces a homomorphism of graded $R_{\beta'}$-algebras
\[
F^*\colon \mathrm{MW}^*(\Sigma',\beta')\longrightarrow\mathrm{MW}^*(\Sigma,\beta).
\]
The pullback $F^*$ is given as follows.

\begin{theorem}\label{thmpul}
  Fix a generic vector $v$ for $\Phi$.
  For every $\mathcal{W}\in \mathrm{MW}^k(\Sigma',\beta')$ and every $\sigma\in \Sigma$, we have 
  \[
  (F^*\mathcal{W})(\sigma)=\sum_{\sigma'}[L'\colon \Phi(L)+L'_{\sigma'}]g^*(\mathcal{W}(\sigma')),
  \]
  where the sum is over all cones $\sigma'\in\Sigma'$ satisfying
  \[
  \Phi_\mathbb{R}(\sigma)\subseteq \sigma',\quad \mathrm{codim}(\sigma')=\mathrm{codim}(\sigma),\quad \Phi_\mathbb{R}(L_\mathbb{R})\cap (\sigma'+v)\neq\emptyset.
  \]
\end{theorem}
\begin{proof}
  Choose $\alpha\in A^k_{\mathrm{op}}(\mathcal{X}_{\Sigma',\beta'})$ such that $\mathcal{W}=\mathcal{W}_\alpha$.
  Let $p_2\colon X_\Sigma\times X_{\Sigma'}\to X_{\Sigma'}$ be the projection, which is proper since $\Sigma$ is complete.
  Since $\mathrm{dim}(V(\sigma_1))=\mathrm{codim}(\sigma_1)$, we have 
  \begin{align*}
  (p_2)^{G_\beta}_*(i_{\sigma_1}\times i_{\sigma'})_*^{G_\beta}[V(\sigma_1)\times V(\sigma')]_{G_\beta}=\begin{cases} (i_{\sigma'})_*^{G_\beta}[V(\sigma')]_{G_\beta}, & \text{if}\ \sigma_1\ \text{is\ maximal} \\ 0, & \text{otherwise}. \end{cases}
  \end{align*}
  Since $p_2\circ \Gamma=f_\Phi$ and $L_{\sigma_1}=L$ for every maximal cone $\sigma_1\in\Sigma$, \autoref{lemgra} yields 
  \[
  (f_\Phi\circ i_\sigma)_*^{G_\beta}[V(\sigma)]_{G_\beta}=\sum_{(\sigma_1,\sigma')}[L'\colon\Phi(L)+L'_{\sigma'}](i_{\sigma'})^{G_\beta}_*[V(\sigma')]_{G_\beta},
  \]
  where the sum is taken over pairs $(\sigma_1,\sigma')\in\Sigma_{\mathrm{max}}\times\Sigma'$ satisfying 
  \[
  \sigma\subseteq \sigma_1,\ \Phi_\mathbb{R}(\sigma)\subseteq \sigma',\ \mathrm{codim}(\sigma')=\mathrm{codim}(\sigma),\ \Phi_\mathbb{R}(\sigma_1)\cap (\sigma'+v)\neq\emptyset.
  \]
  By \autoref{lemred} below, the sum over the pairs $(\sigma_1,\sigma')$ reduces to the sum over $\sigma'$ in the statement.
  Let $q'\colon X_{\Sigma'}\to \mathrm{Spec}(k)$ be the structure morphism.
  We obtain 
  \begin{align*}
    (F^*\mathcal{W})(\sigma)&=(q_\sigma)_*^{G_\beta}(f_\beta^*g^*_{\Sigma'}\alpha\cap [V(\sigma)]_{G_\beta})\\
                            &=(q')_*^{G_\beta}\left(g_{\Sigma'}^*\alpha\cap(f_\Phi\circ i_\sigma)_*^{G_\beta}[V(\sigma)]_{G_\beta}\right)\\
                            &=\sum_{\sigma'}[L'\colon\Phi(L)+L'_{\sigma'}](q_{\sigma'})^{G_\beta}_*(g_{\Sigma'}^*\alpha\cap[V(\sigma')]_{G_\beta})\\
                            &=\sum_{\sigma'}[L'\colon\Phi(L)+L'_{\sigma'}]g^*(\mathcal{W}(\sigma')),
  \end{align*}
  where the last equality follows from \autoref{lempul} applied to $V(\sigma')$ and the restriction of $\alpha$ to $V(\sigma')$.
\end{proof}

\begin{lemma}\label{lemred}
  Let $v$ be generic for $\Phi$.
  Suppose that $\sigma\in\Sigma$ and $\sigma'\in\Sigma'$ satisfy $\Phi_{\mathbb{R}}(\sigma)\subseteq\sigma'$ and $\mathrm{codim}(\sigma')=\mathrm{codim}(\sigma)$.
  Then there exists a unique maximal cone $\sigma_1\in\Sigma$ containing $\sigma$ with $\Phi_\mathbb{R}(\sigma_1)\cap(\sigma'+v)\neq\emptyset$ if and only if $\Phi_\mathbb{R}(L_\mathbb{R})\cap(\sigma'+v)\neq\emptyset$.
\end{lemma}
\begin{proof}
  The ``only-if'' direction is clear.
  Suppose that $\Phi_\mathbb{R}(L_\mathbb{R})\cap(\sigma'+v)\neq\emptyset$.
  Choose $y\in L_\mathbb{R}$ such that $\Phi_\mathbb{R}(y)\in\sigma'+v$, and choose $a\in\mathrm{relint}(\sigma)$.
  Since $\Sigma$ is complete, there exists a maximal cone $\sigma_1$ containing $\sigma$ such that $a+t^{-1}y\in\sigma_1$ for sufficiently large $t>0$.
  Then $ta+y\in\sigma_1$ and $\Phi_\mathbb{R}(ta+y)\in\sigma'+v$.
  This proves existence.

  Suppose that $\sigma_2$ also satisfies the required conditions.
  Choose $x_i\in\sigma_i$ such that $\Phi_\mathbb{R}(x_i)\in\sigma'+v$ for $i=1,2$.
  Since $\mathrm{span}(\sigma_1)=L_\mathbb{R}$, \autoref{lemge} yields $\Phi_\mathbb{R}(L_\mathbb{R})+\mathrm{span}(\sigma')=L'_\mathbb{R}$.
  From $\mathrm{codim}(\sigma)=\mathrm{codim}(\sigma')$, this yields an isomorphism
  \[
  \overline{\Phi_\mathbb{R}}\colon L_\mathbb{R}/\mathrm{span}(\sigma)\stackrel{\sim}{\longrightarrow}L'_\mathbb{R}/\mathrm{span}(\sigma').
  \] 
  Since $\Phi_\mathbb{R}(x_1-x_2)\in \mathrm{span}(\sigma')$, we have $x_1-x_2\in\mathrm{span}(\sigma)$, and hence there exist $b_1,b_2\in\sigma$ such that $x_1+b_1=x_2+b_2\in\sigma_1\cap\sigma_2$.
  Moreover, $\Phi_\mathbb{R}(x_1+b_1)\in\sigma'+v$, and \autoref{lemge} gives 
  \[\Phi_\mathbb{R}(\mathrm{span}(\sigma_1\cap\sigma_2))+\mathrm{span}(\sigma')=L'_\mathbb{R}.\]
  The isomorphism $\overline{\Phi_\mathbb{R}}$ then implies that $\mathrm{span}(\sigma_1\cap\sigma_2)=L_\mathbb{R}$, so $\sigma_1=\sigma_2$.
\end{proof}

\begin{remark}
  If $\beta=\mathrm{id}_L$ and $\beta'=\mathrm{id}_{L'}$, \autoref{thmpul} agrees with \cite[Corollary~4.7]{FULTON1997335}.
  Consider also the morphism $(\mathrm{id}_L,0)\colon (\Sigma,\mathrm{id}_L)\to (\Sigma,0\colon L\to 0)$, which induces the natural morphism $X_\Sigma\to [X_\Sigma/T_L]$.
  Under the identifications in \autoref{remfsp}, the induced pullback is the homomorphism from $PP^*(\Sigma)$ to $\mathrm{MW}^*(\Sigma)$ described in \cite[Theorem~1.4]{KatzPayne}.
\end{remark}

\subsection{Pullback to the canonical stack}
In this subsection, we describe the pullback along the canonical stack morphism in terms of the Stanley--Reisner presentation and give a sufficient condition for its injectivity.
We recall the canonical stack of \cite[Section~5]{GS1}, which is a \textit{stacky resolution} of singularities.

Let $(\Sigma,\beta\colon L\to N)$ be a non-strict stacky fan with $\Sigma$ complete.
Set $\widetilde{L}=\mathbb{Z}^{\Sigma(1)}$, with standard basis $\{e_\rho\}_{\rho\in\Sigma(1)}$.
For each $\sigma\in\Sigma$, let $\widetilde{\sigma}$ be the cone generated by $\{e_\rho\mid\rho\in\sigma(1)\}$, and let $\widetilde{\Sigma}$ be the fan generated by all the $\widetilde{\sigma}$.
Define a homomorphism $\Phi\colon\widetilde{L}\to L$ by $e_\rho\mapsto u_\rho$, and set $\widetilde{\beta}=\beta\circ\Phi$. 
Then the morphism of non-strict stacky fans $(\Phi,\mathrm{id}_N)\colon(\widetilde{\Sigma},\widetilde{\beta})\longrightarrow (\Sigma,\beta)$ induces a toric morphism 
\[
\pi=g_\Sigma\circ f_{\widetilde{\beta}}\colon\mathcal{X}_{\widetilde{\Sigma},\widetilde{\beta}}\longrightarrow\mathcal{X}_{\Sigma,\beta},
\]
with the notation of \autoref{subsecpmw}.

\begin{definition}[{\cite[Definition~5.1]{GS1}}]
  We call $\mathcal{X}_{\widetilde{\Sigma},\widetilde{\beta}}$ the \textit{canonical stack} over $\mathcal{X}_{\Sigma,\beta}$, and we call $\pi$ a \textit{canonical stack morphism}.
\end{definition}

Since $\widetilde{\Sigma}$ is smooth, cap product with $[X_{\widetilde{\Sigma}}]_{G_{\widetilde{\beta}}}$ identifies $A^*_\mathrm{op}(\mathcal{X}_{\widetilde{\Sigma},\widetilde{\beta}})$ with $A^*(\mathcal{X}_{\widetilde{\Sigma},\widetilde{\beta}})$.
By \cite[Proposition~3.1]{suzuki2026integralchowringsmooth}, we have an isomorphism of graded $R_\beta$-algebras 
\begin{align}\label{propsuz}
A^*(\mathcal{X}_{\widetilde{\Sigma},\widetilde{\beta}})\cong \mathrm{SR}(\Sigma,\beta).
\end{align}
Therefore, by \autoref{thmmain}, the pullback along $\pi$ induces a homomorphism of graded $R_\beta$-algebras 
\[
\pi^*\colon\mathrm{MW}^*(\Sigma,\beta)\longrightarrow\mathrm{SR}(\Sigma,\beta).
\]

\begin{theorem}\label{propcan}
  Fix a generic vector $v\in L$ for $\Phi$.
  For each $\tau\in\widetilde{\Sigma}$, set $S_\tau=\{\rho\in\Sigma(1)\mid e_\rho\in\tau\}$.
  Then, for every $\mathcal{W}\in\mathrm{MW}^k(\Sigma,\beta)$, we have 
  \[
  \pi^*\mathcal{W}=\sum_{(\tau,\sigma)}\bigg[L\colon L_\sigma+\sum_{\rho\in S_\tau}\mathbb{Z}u_\rho\bigg]\mathcal{W}(\sigma)\prod_{\rho\in S_\tau}x_\rho,
  \]
  where the sum is taken over all pairs $(\tau,\sigma)\in \widetilde{\Sigma}\times \Sigma$ satisfying $\mathrm{codim}(\sigma)=\mathrm{dim}(\tau)$ and $\Phi_\mathbb{R}(\tau)\cap (\sigma+v)\neq\emptyset$.
\end{theorem}
\begin{proof}
  Choose $\alpha\in A^k_\mathrm{op}(\mathcal{X}_{\Sigma,\beta})$ such that $\mathcal{W}=\mathcal{W}_\alpha$.
  Let $\Gamma$ be the graph of $f_\Phi$, and let $p_1$, $p_2$ be the projections from $X_{\widetilde{\Sigma}}\times X_\Sigma$.
  Since $X_\Sigma$ is complete, $p_1$ is proper.
  For cones $\tau\in \widetilde{\Sigma}$ and $\sigma\in \Sigma$, let $\mathrm{pr}_1$ and $\mathrm{pr}_2$ be the projections from $V(\tau)\times V(\sigma)$.
  By construction, we have $\Phi(\widetilde{L}_\tau)=\sum_{\rho\in S_\tau}\mathbb{Z}u_\rho$.
  Applying \autoref{lemgra} to the zero cone of $\widetilde{\Sigma}$, we obtain 
  \begin{align*}
    \pi^*\alpha\cap[X_{\widetilde{\Sigma}}]_{G_{\widetilde{\beta}}}&=(p_1)^{G_{\widetilde{\beta}}}_*((g_\Sigma^*\alpha)_{p_2}(\Gamma_*^{G_{\widetilde{\beta}}}[X_{\widetilde{\Sigma}}]_{G_{\widetilde{\beta}}}))\\
                                                                   &=\sum_{(\tau,\sigma)}\bigg[L\colon L_\sigma+\sum_{\rho\in S_\tau}\mathbb{Z}u_\rho\bigg](i_\tau)^{G_{\widetilde{\beta}}}_*(\mathrm{pr}_1)^{G_{\widetilde{\beta}}}_*((g^*_\Sigma\alpha)_{i_\sigma\circ\mathrm{pr}_2}([V(\tau)\times V(\sigma)]_{G_{\widetilde{\beta}}})),
  \end{align*}
  where the sum is as in the statement.
  Let $q_\tau\colon V(\tau)\to \mathrm{Spec}(k)$ be the structure morphism.
  By \autoref{lempul}, we have 
  \begin{align*}
    (i_\tau)^{G_{\widetilde{\beta}}}_*(\mathrm{pr}_1)_*^{G_{\widetilde{\beta}}}((g_\Sigma^*\alpha)_{i_\sigma\circ\mathrm{pr}_2}([V(\tau)\times V(\sigma)]_{G_{\widetilde{\beta}}}))&=(i_\tau)_*^{G_{\widetilde{\beta}}}(\mathrm{pr}_1)^{G_{\widetilde{\beta}}}_*(\mathrm{pr}_2)^*_{G_{\widetilde{\beta}}}(g_\Sigma^*\alpha\cap [V(\sigma)]_{G_{\widetilde{\beta}}})\\
                                                                                                                                                                               &=(i_\tau)_*^{G_{\widetilde{\beta}}}(q_\tau)^*_{G_{\widetilde{\beta}}}(q_\sigma)^{G_{\widetilde{\beta}}}_*(g^*_\Sigma\alpha\cap[V(\sigma)]_{G_{\widetilde{\beta}}})\\
                                                                                                                                                                               &=(i_\tau)_*^{G_{\widetilde{\beta}}}(q_\tau)^*_{G_{\widetilde{\beta}}}g^*_{\mathrm{Spec}(k)}((q_\sigma)_*^{G_\beta}(\alpha\cap[V(\sigma)]_{G_\beta}))\\
                                                                                                                                                                               &=(i_\tau)_*^{G_{\widetilde{\beta}}}(q_\tau)^*_{G_{\widetilde{\beta}}}g^*_{\mathrm{Spec}(k)}(\mathcal{W}(\sigma))\\
                                                                                                                                                                               &=g^*(\mathcal{W}(\sigma))(i_\tau)_*^{G_{\widetilde{\beta}}}[V(\tau)]_{G_{\widetilde{\beta}}}.
  \end{align*}
  Since \eqref{propsuz} is an isomorphism of graded $R_\beta$-algebras via $g^*$ and identifies $(i_\tau)_*^{G_{\widetilde{\beta}}}[V(\tau)]_{G_{\widetilde{\beta}}}$ with $\prod_{\rho\in S_\tau}x_\rho$, the assertion follows.
\end{proof}

We next consider the injectivity of $\pi^*$.

\begin{proposition}\label{propinj}
  Let $e_\beta$ be the exponent of the torsion subgroup $D(G_\beta)_{\mathrm{tor}}$, and set 
  \[
  d_\Sigma=\mathrm{lcm}_{\sigma\in\Sigma}\bigg[L_\sigma\colon\sum_{\rho\in\sigma(1)}\mathbb{Z}u_\rho\bigg].
  \]
  For every $k\ge 0$, the kernel of the pullback $\pi^*\colon \mathrm{MW}^k(\Sigma,\beta)\to \mathrm{SR}^k(\Sigma,\beta)$ is annihilated by $\mathrm{gcd}(e_\beta,d_\Sigma^k)$.
  In particular, $\pi^*$ is injective with rational coefficients, and if $\mathrm{gcd}(e_\beta,d_\Sigma)=1$, then the pullback $\pi^*\colon\mathrm{MW}^*(\Sigma,\beta)\to\mathrm{SR}(\Sigma,\beta)$ is injective.
\end{proposition}
\begin{proof}
  Let $\Delta$ be a smooth subdivision of $\Sigma$, and let $F\colon\mathcal{X}_{\Delta,\beta}\to \mathcal{X}_{\Sigma,\beta}$ be the morphism induced by the morphism of non-strict stacky fans $(\mathrm{id}_L,\mathrm{id}_N)\colon (\Delta,\beta)\to(\Sigma,\beta)$.
  By \autoref{thmpul}, the pullback $F^*$ is given by 
  \begin{align*}
    (F^*\mathcal{W})(\tau)=\begin{cases} \mathcal{W}(\sigma_\tau), & \mathrm{dim}(\tau)=\mathrm{dim}(\sigma_\tau), \\ 0, & \mathrm{otherwise} \end{cases}
  \end{align*}
  where $\sigma_\tau$ denotes the smallest cone of $\Sigma$ containing $\tau$.
  Since every cone $\sigma\in\Sigma$ contains a cone of $\Delta$ of the same dimension, $F^*$ is injective.

  By the definition of $d_\Sigma$, for every $\eta\in\Delta(1)$, we can write 
  \[
  d_\Sigma u_\eta=\sum_{\rho\in\sigma_\eta(1)}b_{\eta,\rho}u_\rho,\quad b_{\eta,\rho}\in\mathbb{Z}.
  \]
  Since $u_\eta$ lies in the relative interior of $\sigma_\eta$, we can also write 
  \[
  u_\eta=\sum_{\rho\in\sigma_\eta(1)}c_{\eta,\rho}u_\rho,\quad c_{\eta,\rho}\in\mathbb{Q}_{>0}.
  \]
  Choose a positive integer $l$ such that $lc_{\eta,\rho}\in\mathbb{Z}$ and $b_{\eta,\rho}+le_\beta c_{\eta,\rho}\in\mathbb{Z}_{>0}$ for all $\eta\in\Delta(1)$ and $\rho\in\sigma_\eta(1)$, and set $a=d_\Sigma+le_\beta$.
  Then $au_\eta=\sum_{\rho\in\sigma_\eta(1)}(b_{\eta,\rho}+le_\beta c_{\eta,\rho})u_\rho$.

  Let $\mathcal{X}_{\widetilde{\Delta},\beta\circ\Phi_\Delta}$ be the canonical stack over $\mathcal{X}_{\Delta,\beta}$, where $\Phi_\Delta\colon \mathbb{Z}^{\Delta(1)}\to L$ is given by $e_\eta\mapsto u_\eta$.
  Define a lattice homomorphism $B\colon \mathbb{Z}^{\Delta(1)}\to \mathbb{Z}^{\Sigma(1)}$ by $B(e_\eta)=\sum_{\rho\in\sigma_\eta(1)}(b_{\eta,\rho}+le_\beta c_{\eta,\rho})e_\rho$.
  Since the coefficients are positive, we have $B(e_\eta)\in\widetilde{\sigma_\eta}\subseteq\widetilde{\sigma_\tau}$ for every $\tau\in\Delta$ and $\eta\in\tau(1)$.
  It follows that $B_\mathbb{R}(\widetilde{\tau})\subseteq\widetilde{\sigma_\tau}$ for every $\tau\in\Delta$.
  By construction, the following diagram commutes:
  \[
  \begin{tikzpicture}[>=stealth]
    \node (A) at (0,0) {$\mathbb{Z}^{\Delta(1)}$};
    \node (B) at (2,0) {$\mathbb{Z}^{\Sigma(1)}$};
    \node (C) at (0,-1.2) {$L$};
    \node (D) at (2,-1.2) {$L$};
    \node (E) at (0,-2.4) {$N$};
    \node (F) at (2,-2.4) {$N$\rlap{.}};
    \draw[->] (A) -- node[above] {$\scriptstyle B$} (B);
    \draw[->] (A) -- node[left] {$\scriptstyle \Phi_\Delta$} (C);
    \draw[->] (B) -- node[right] {$\scriptstyle \Phi$}   (D);
    \draw[->] (C) -- node[above] {$\scriptstyle a\cdot\mathrm{id}_L$} (D);
    \draw[->] (C) -- node[left] {$\scriptstyle \beta$} (E);
    \draw[->] (D) -- node[right] {$\scriptstyle \beta$} (F);
    \draw[->] (E) -- node[above] {$\scriptstyle a\cdot\mathrm{id}_N$} (F);
  \end{tikzpicture}
  \]
  Thus $(B,a\cdot\mathrm{id}_N)$ is a morphism of non-strict stacky fans $(\widetilde{\Delta},\beta\circ\Phi_\Delta)\to (\widetilde{\Sigma},\widetilde{\beta})$.
  Since $\Delta$ is smooth, we identify its canonical stack with $\mathcal{X}_{\Delta,\beta}$ \cite[p.~1048]{GS1} and obtain the induced morphism $F_B\colon \mathcal{X}_{\Delta,\beta}\to \mathcal{X}_{\widetilde{\Sigma},\widetilde{\beta}}$.
  Let $F_a\colon\mathcal{X}_{\Delta,\beta}\to \mathcal{X}_{\Sigma,\beta}$ be the morphism induced by $(a\cdot\mathrm{id}_L,a\cdot\mathrm{id}_N)$.
  The commutativity of the above diagram gives $F_a=\pi\circ F_B$.

  For every $\mathcal{W}\in\mathrm{MW}^k(\Sigma,\beta)$, \autoref{thmpul} yields
  \begin{align*}
    (F_a^*\mathcal{W})(\tau)=\begin{cases} [L\colon aL+L_{\sigma_\tau}]g_a^*(\mathcal{W}(\sigma_\tau)), & \mathrm{dim}(\tau)=\mathrm{dim}(\sigma_\tau), \\ 0, & \mathrm{otherwise}, \end{cases}
  \end{align*}
  where $g_a\colon G_\beta\to G_\beta$ denotes multiplication by $a$.
  Since the homomorphism $g_a^*$ acts on $R_\beta^q$ by multiplication by $a^q$ for $q\ge 0$, we have 
  \[
  [L\colon aL+L_\sigma]g_a^*(\mathcal{W}(\sigma))=a^{\mathrm{codim}(\sigma)}a^{k-\mathrm{codim}(\sigma)}\mathcal{W}(\sigma)=a^k\mathcal{W}(\sigma).
  \]
  Therefore, we obtain $F_a^*\mathcal{W}=a^kF^*\mathcal{W}$.

  Let $\mathcal{W}\in\mathrm{MW}^k(\Sigma,\beta)$ satisfy $\pi^*\mathcal{W}=0$. 
  Then 
  \[
  0=F_B^*\pi^*\mathcal{W}=F_a^*\mathcal{W}=a^kF^*\mathcal{W}=F^*(a^k\mathcal{W}),
  \]
  and the injectivity of $F^*$ gives $a^k\mathcal{W}=0$.
  Every torsion element of $R_\beta$ lies in the ideal generated by $D(G_\beta)_{\mathrm{tor}}$ and is therefore annihilated by $e_\beta$.
  Thus we also have $e_\beta\mathcal{W}=0$, so that $\mathrm{gcd}(d_\Sigma^k,e_\beta)\mathcal{W}=\mathrm{gcd}(a^k,e_\beta)\mathcal{W}=0$.  
\end{proof}

\begin{example}
  We continue \autoref{exam1}. 
  The canonical stack morphism is induced by the following morphism of non-strict stacky fans:
  \[
  \begin{tikzpicture}[>=stealth]
    \node at (-5.1,3.0) {$\widetilde\Sigma=$};
    \begin{scope}[shift={(-3,2.2)},scale=.65, x={(1cm,-.25cm)}, y={(-.65cm,-.5cm)}, z={(0cm,1cm)}]
      \fill[gray!36] (0,0,0) -- plot[domain=0:90,samples=30] ({2*cos(\x)},{2*sin(\x)},0) -- cycle;
      \fill[gray!26] (0,0,0) -- plot[domain=0:90,samples=30] (0,{2*cos(\x)},{2*sin(\x)}) -- cycle;
      \fill[gray!16] (0,0,0) -- plot[domain=0:90,samples=30] ({2*cos(\x)},0,{2*sin(\x)}) -- cycle;
      \draw[->] (0,0,0)--(2.35,0,0) node[right] {$\scriptstyle e_{\rho_1}$};
      \draw[->] (0,0,0)--(0,2.35,0) node[below left] {$\scriptstyle e_{\rho_2}$};
      \draw[->] (0,0,0)--(0,0,2.35) node[above] {$\scriptstyle e_{\rho_3}$};
      \node at (0.85,0.85,0) {$\scriptstyle\widetilde{\sigma}_{12}$};
      \node at (0,0.85,0.85) {$\scriptstyle\widetilde{\sigma}_{23}$};
      \node at (0.85,0,0.85) {$\scriptstyle\widetilde{\sigma}_{31}$};
    \end{scope}
    \node at (1.45,3.0) {$\Sigma=$};
    \begin{scope}[shift={(3,2.2)},scale=.62]
      \fill[gray!16] (0,0)--(2,0)--(2,2)--(0,2)--cycle;
      \fill[gray!26] (0,0)--(0,2)--(-1,2)--(-1,-2)--cycle;
      \fill[gray!36] (0,0)--(-1,-2)--(2,-2)--(2,0)--cycle;
      \draw[->] (0,0) -- (2.2,0) node[right] {$\scriptstyle\rho_1$};
      \draw[->] (0,0) -- (0,2.2) node[above] {$\scriptstyle\rho_3$};
      \draw[->] (0,0) -- node[pos=.78,left] {$\scriptstyle\rho_2$} (-1,-2);
      \node at (1,1) {$\scriptstyle \sigma_{31}$};
      \node at (-0.5,0.3) {$\scriptstyle \sigma_{23}$};
      \node at (0.7,-0.8) {$\scriptstyle \sigma_{12}$};
    \end{scope}
    \node (Lt) at (-3,0) {$\widetilde L=\mathbb{Z}^3$};
    \node (L) at (3,0) {$L=\mathbb{Z}^2$};
    \node (Nt) at (-3,-1.65) {$N=\mathbb{Z}^2$};
    \node (N) at (3,-1.65) {$N=\mathbb{Z}^2$\rlap{.}};
    \draw[->] (Lt) -- node[above] {$\scriptstyle\Phi=\begin{psmallmatrix}1&-1&0\\0&-n&1\end{psmallmatrix}$} (L);
    \draw[->] (Lt) -- node[left] {$\scriptstyle\widetilde\beta=\begin{psmallmatrix}1&-1&0\\0&-mn&m\end{psmallmatrix}$} (Nt);
    \draw[->] (L) -- node[right] {$\scriptstyle\beta=\begin{psmallmatrix}1&0\\0&m\end{psmallmatrix}$} (N);
    \draw[->] (Nt) -- node[below] {$\scriptstyle\mathrm{id}_N$} (N);
  \end{tikzpicture}
  \]
  We have $X_{\widetilde{\Sigma}}=\mathbb{A}^3\setminus\{0\}$, $D(G_{\widetilde{\beta}})\cong \mathbb{Z}\oplus \mathbb{Z}/m\mathbb{Z}$, and $\delta_{\widetilde{\beta}}=\begin{psmallmatrix} 1 & 1 & n \\ 0 & 0 & 1 \end{psmallmatrix}\colon \widetilde{L}^*\to D(G_{\widetilde{\beta}})$.
  Thus the canonical stack morphism is
  \[
  \pi\colon [(\mathbb{A}^3\setminus\{0\})/(\mathbb{G}_m\times\mu_m)]\longrightarrow [\mathbb{P}(1,1,n)/\mu_m],
  \]
  where the action of $\mathbb{G}_m\times \mu_m$ is given by $(\lambda,\zeta)\cdot(z_1,z_2,z_3)=(\lambda z_1,\lambda z_2,\lambda^n\zeta z_3)$.
  Setting $x_i=x_{\rho_i}$, we obtain 
  \begin{align*}
    \mathrm{SR}(\Sigma,\beta)&=\frac{\mathbb{Z}[t,x_1,x_2,x_3]}{(mt,x_1x_2x_3,x_1-x_2,x_3-nx_2-t)}\\
                             &\cong\frac{\mathbb{Z}[t,x]}{(mt,x^2(nx+t))}.
  \end{align*}
  For the generic vector $v=(2,1)$, the pairs appearing in the sum in \autoref{propcan} are $(0,\sigma_{23})$, $(\widetilde{\rho}_1,\rho_2)$, and $(\widetilde{\sigma}_{31},0)$, with lattice indices $1,n,1$, respectively. Hence 
  \[
  \pi^*\mathcal{W}=\mathcal{W}(\sigma_{23})+n\mathcal{W}(\rho_2)x_1+\mathcal{W}(0)x_1x_3.
  \]
  Using the basis of $\mathrm{MW}^*(\Sigma,\beta)$ in \autoref{exam1}, we obtain the pullback homomorphism 
  \[
  \pi^*\colon\frac{\mathbb{Z}[t,H,P]}{(mt,H^2+tH-nP,HP,P^2)}\longrightarrow \frac{\mathbb{Z}[t,x]}{(mt,x^2(nx+t))}
  \]
  given by $t\mapsto t$, $H\mapsto nx$, and $P\mapsto x(nx+t)$.
  Here $e_\beta=m$ and $d_\Sigma=n$.
  In this example, we see that $\pi^*$ is injective if and only if $\mathrm{gcd}(m,n)=1$.
\end{example}

\bibliographystyle{alpha}
\bibliography{AGmath}

\end{document}